\documentclass[11pt]{article}
\usepackage{float}
\usepackage[T1]{fontenc}
\usepackage{booktabs,longtable,array}
\usepackage[utf8]{inputenc}
\usepackage{lmodern}
\usepackage[letterpaper,margin=1in]{geometry}
\usepackage{amsmath,amssymb,amsthm,mathtools}
\usepackage{booktabs}
\usepackage{enumitem}
\usepackage{microtype}

\allowdisplaybreaks
\setlist{nosep}

\newtheorem{theorem}{Theorem}[section]
\newtheorem{conjecture}[theorem]{Conjecture}
\newtheorem{question}[theorem]{Question}
\newtheorem{lemma}[theorem]{Lemma}
\newtheorem{proposition}[theorem]{Proposition}
\newtheorem{corollary}[theorem]{Corollary}
\theoremstyle{remark}

\begin{document}
\title{On Tuza's conjecture
for complete 4-partite graphs}

\author{
Yuan Chen$^{1}$\footnote{E-mail: cheny@wtu.edu.cn (Corresponding author).},\,
Zhiquan Hu$^2$\footnote{E-mail:
hu$_-$zhiq@aliyun.com.}\\[2mm]
$^{1}$Research Center of Nonlinear Science\\
School of Mathematics and Statistics\\
Wuhan Textile University\\
Wuhan 430200, P.R. China\\
\\
$^2$Faculty of Mathematics and Statistics\\
Central China Normal University\\
Wuhan  430079, P.R. China
}

\date{}
\maketitle{}

\begin{abstract}
For a graph $G$, let $\nu(G)$ and $\tau(G)$ denote the maximum number of edge-disjoint triangles in $G$ and the minimum size of an edge set intersecting every triangle of $G$, respectively. In 1981, Tuza conjectured that $\tau(G)\le 2\nu(G)$ for every graph $G$.
In this paper, we prove that $\tau(G)\le \frac65\nu(G)$ for every complete 4-partite graph $G$ with $|V(G)|\geq 6$. Moreover, the constant $\frac{6}{5}$ is best possible, with equality attained by $K_{2,2,2,1}$ and $K_{3,3,3,1}$.

\medskip



\end{abstract}

\section{Introduction}

Throughout this paper, we consider only finite simple graphs. The vertex set of $G$ is denoted by $V(G)$, and its edge set by $E(G)$. Their cardinalities, $|V(G)|$ and $|E(G)|$, are the order and size of $G$, respectively. For notation not specified here, we follow~\cite{Diestel2010}. A triangle packing in $G$ is a family of pairwise edge-disjoint  triangles. A triangle hitting set is an edge set intersecting every triangle of $G$. We write $\nu(G)$ for the maximum size of a triangle packing and $\tau(G)$ for the minimum size of a triangle
hitting set in $G$.

For every graph $G$, it is immediate that $\nu(G)\leq \tau(G)\leq 3\nu(G)$. Indeed, a triangle hitting set intersects every triangle in a triangle packing, while deleting all $3\nu (G)$ edges used by a maximum packing leaves a triangle-free graph. In 1981, Tuza~\cite{Tuza1984} conjectured that the coefficient $3$ in the upper bound can be improved to $2$.

\begin{conjecture}[Tuza~\cite{Tuza1984}]\label{conj1.1}
The inequality $\tau(G)\leq 2\nu(G)$ holds for every graph $G$.
\end{conjecture}

The constant $2$ in Conjecture~\ref{conj1.1} would be best possible, as equality holds for both $K_4$ and $K_5$. Taking disjoint unions of copies of $K_4$ and $K_5$ yields infinitely many further graphs satisfying $\tau(G)=2\nu(G)$. However, the conjecture remains open in general. Haxell~\cite{Haxell1999} established that $\tau(G)\leq \frac{66}{23}\nu(G)$ for every graph $G$. Very recently, this was improved to $\tau(G)\le \frac{8}{3}\nu(G)$ by Vuong~\cite{Vuong2026}.

Tuza's conjecture is known to hold for several particular graph classes. Tuza~\cite{Tuza1990} established the conjecture for three graph classes: planar graphs, $K_5$-free chordal graphs, and $n$-vertex graphs with at least $\frac{7}{16}n^2$ edges. Aparna Lakshmanan, Bujtás and
Tuza~\cite{Lakeshmanan2012} proved the conjecture for triangle-$3$-colorable graphs, a class containing all $4$-colorable graphs.  Munaro~\cite{Munaro2018} obtained bounds with constants below $2$ for several subclasses of $K_4$-free graphs. Further results cover graphs with maximum average degree less than $7$~\cite{Puleo2015}, graphs of treewidth at most $6$ (including $K_8$-free chordal graphs)~\cite{Botler2021}, and threshold graphs~\cite{Bonamy2022}.

Researchers have also studied equality cases in bounds relating triangle packings and triangle hitting sets. Cui, Haxell and Ma~\cite{Cui2009} characterized the planar graphs attaining equality in Tuza’s conjecture. For $K_4$-free planar graphs, Haxell, Kostochka and Thomassé~\cite{Haxell2012} proved the stronger bound $\tau(G)\leq\frac32\nu(G)$ and characterized its equality cases.

In recent years, multipartite graphs have attracted considerable attention in the study of Tuza’s conjecture. For a tripartite graph $G$,  $\tau(G)\leq 1.956\nu(G)$ is due to Haxell and Kohayakawa~\cite{Haxell1998}. Szestopalow~\cite{Szestopalow2016} subsequently reduced the coefficient to $\frac{28}{15}$. The result of Aparna Lakshmanan, Bujtás and Tuza~\cite{Lakeshmanan2012} also implies Tuza's conjecture for every $4$-partite graph, since such graphs are $4$-colorable. For complete $4$-partite graphs, it is natural to ask how far the constant $2$ can be reduced.

In 2025, a sharper estimate for complete $4$-partite graphs was obtained by Chahua and Gutiérrez~\cite{ChahuaGutierrez} in their study of dense graphs.

\begin{theorem}[Chahua and Gutiérrez \cite{ChahuaGutierrez}]\label{thm1.2}
For every complete $4$-partite graph $G$ with $|V(G)|\geq 5$, $\tau(G)\leq\frac32\nu(G)$.
The bound is attained when $G=K_{2,1,1,1}$.
\end{theorem}

Since the  example attaining equality in Theorem~\ref{thm1.2} has exactly five vertices, Chahua and Gutiérrez~\cite{ChahuaGutierrez} posed the following questions in the concluding remarks of their paper.

\begin{question}[Chahua and Gutiérrez \cite{ChahuaGutierrez}]\label{ques1.3}
Is there  an infinite family of complete $4$-partite graphs $G$ attaining the ratio of $\tau(G)/\nu(G)=\frac32$, or is $K_{2,1,1,1}$ the only complete $4$-partite graph attaining this ratio?
\end{question}

\begin{question}[Chahua and Gutiérrez~ \cite{ChahuaGutierrez}]\label{ques1.4}
Does there exist a constant $c<\frac32$ such that $\tau(G)\leq c\,\nu(G)$
for every complete $4$-partite graph $G$ with $|V(G)|\geq 6$?
\end{question}

Most recently, Ning, Wang and Zeng~\cite{NingWangZeng} resolved both questions. They established the improved bound in Theorem~\ref{thm1.5}, which implies that equality in Theorem~\ref{thm1.2} occurs only for $K_{2,1,1,1}$.

\begin{theorem}[Ning, Wang and Zeng~\cite{NingWangZeng}]\label{thm1.5}
If $G$ is a complete $4$-partite graph with $|V(G)|\geq 6$, then $\tau(G)\leq\frac{22}{15}\nu(G)$.
\end{theorem}

In this paper, we obtain a sharp bound for complete 4-partite graphs with $|V(G)|\geq6$, improving the estimate in Theorem~\ref{thm1.5}.

\begin{theorem}\label{thm1.6}
If $G$ is a complete $4$-partite graph with $|V(G)|\geq 6$, then $\tau(G)\leq\frac{6}{5}\nu(G)$. Moreover, the constant $\frac65$ is best possible, with equality attained by $K_{2,2,2,1}$ and $K_{3,3,3,1}$.
\end{theorem}

We write $K_{a,b,c,d}$ for the complete $4$-partite graph
with partite sets $A,B,C$ and $D$ of sizes $a,b,c$ and $d$, respectively,
where $a\geq b\geq c\geq d\geq1$. Set $L:=ad+bc$. For $a\geq b+c+1$, the inequality in Theorem~\ref{thm1.6} follows directly from the known bound recalled in Lemma~\ref{lem2.2}(i). We may therefore assume that $a\leq b+c$.
It follows from Lemma~\ref{lem2.1} that $\tau(G)\leq L$.
In fact, we prove the following stronger packing bound.

\begin{theorem}\label{thm1.7}
Let $G=K_{a,b,c,d}$ be a complete $4$-partite graph with $|V(G)|\geq 6$, where
$a\geq b\geq c\geq d\geq 1$ and $a\leq b+c$. Then $\nu(G)\geq \frac{5}{6}L$, where $L=ad+bc$.
\end{theorem}

We begin with the preliminary notation and lemmas in Section 2. Section 3 presents two constructions of  triangle packings. In Section 4, we prove the stronger packing bound stated in Theorem~\ref{thm1.7}.
Section 5 completes the proof of Theorem~\ref{thm1.6}, including
the sharpness of the constant $\frac{6}{5}$. The explicit
packings used in the proof are listed in the Appendix.

\section{Preliminaries}

\subsection{Auxiliary estimates}

For distinct parts $X$ and $Y$, let $E(X,Y)$ be the set of edges joining $X$ and $Y$, and let $K_{X,Y}$ be the complete bipartite graph with parts $X$ and $Y$. We call an edge in $E(X,Y)$ an $XY$-edge. A triangle with one vertex in each of $A$, $B$ and $C$ is called an $ABC$-triangle. Triangles of types $ABD$, $ACD$ and $BCD$ are defined analogously. 
We shall use the following bounds on $\tau(G)$ and $\nu(G)$ due to Chahua and Guti\'errez~\cite{ChahuaGutierrez}.

\begin{lemma}[Proof of Theorem 15 in~\cite{ChahuaGutierrez}]\label{lem2.1}
Let $G=K_{a,b,c,d}$. Then $\tau(G)\le L$.
\end{lemma}

\begin{proof}
Every triangle of type $ABC$ or $BCD$ contains a $BC$-edge, and every
triangle of type $ABD$ or $ACD$ contains an $AD$-edge. Hence,
$E(A,D)\cup E(B,C)$ meets every triangle of $G$. Since $|E(A,D)|+|E(B,C)|=ad+bc=L$, we obtain $\tau(G)\leq L$.
\end{proof}

\begin{lemma}[Proof of Theorem 15 in~\cite{ChahuaGutierrez}]\label{lem2.2}
For $G=K_{a,b,c,d}$, assume $|V(G)|\geq 5$ and $a\geq b\geq c\geq d\ge1$. Then the following statements hold.

\begin{itemize}
\item[$($i$)$] If $a\geq b+c+1$, then $\tau(G)\leq bc+bd+cd\leq \nu(G)$.

\item[$($ii$)$] If $c+d<a\leq b+c$ and $a\geq b+1$, then $\nu(G)\geq L-d$.

\item[$($iii$)$] If $c+d<a\leq b+c$ and $a\leq b+1$, then $\nu(G)\geq bc+bd$.
\end{itemize}
\end{lemma}

\subsection{Balancing results}

A proper edge-coloring of a graph $G$ assigns distinct colors to
edges sharing a vertex. The edges of each color form a color class,
which is a matching, that is, a set of pairwise vertex-disjoint edges.  
We allow empty color classes.

We will use the following two balancing results in Section 3.
The first gives an edge-coloring whose color classes differ in size by
at most one. The second gives a spanning subgraph of a complete
bipartite graph with a prescribed number of edges and degrees
differing by at most one within each part. Thus, both results allow us to choose $ABC$-triangles so that the vertices within each part belong to nearly the same number of selected triangles.

\begin{lemma}[Proof of Theorem 2 in~\cite{Werra1971}]\label{lem2.3}
Suppose that a graph $H$ has a proper edge-coloring with $q$ colors.
Then $H$ has a proper edge-coloring with $q$ colors whose color
classes $M_1,\ldots,M_q$ satisfy $\bigl||M_i|-|M_j|\bigr|\leq 1$
for all  $i,j\in \{1,2,\ldots, q\}$.
\end{lemma}

\begin{proof}
Among all proper $q$-edge-colorings of $H$, choose one
minimizing $\sum\limits_{i=1}^q |M_i|^2$. Suppose that
$|M_i|\geq |M_j|+2$. Apart from isolated vertices, the
subgraph formed by $M_i\cup M_j$ consists of alternating
paths and even cycles. Some path component has one more
edge in $M_i$ than in $M_j$. Interchanging the two colors
on this component preserves properness and decreases the
sum of squares by $2(|M_i|-|M_j|-1)>0$, a contradiction.
Thus, Lemma~\ref{lem2.3} holds.
\end{proof}

\begin{lemma}\label{lem2.4}
For every integer $x$ with $0\le x\le bc$, the complete bipartite graph $K_{b,c}$ with partite sets $B$ and $C$ has an $x$-edge spanning
subgraph $S$ such that the degrees on each side differ by at most one.
Thus, $d_S(u)\in\left\{\left\lfloor\frac{x}{b}\right\rfloor,\left\lceil\frac{x}{b}\right\rceil\right\}$ for each $u\in B$,
and $d_S(v)\in\left\{\left\lfloor\frac{x}{c}\right\rfloor,\left\lceil\frac{x}{c}\right\rceil\right\}$ for each $v\in C$.
\end{lemma}

\begin{proof}
Among all spanning subgraphs of $K_{b,c}$ with $x$ edges, choose
$S$ minimizing $\sum_{z\in B\cup C} d_S(z)^2$.
Suppose that $u$ and $v$ lie in the same part and
$d_S(u)\ge d_S(v)+2$. Choose
$w\in N_S(u)\setminus N_S(v)$.  Replacing $uw$ by $vw$ leaves all degrees in the opposite part
unchanged and changes the sum of squares by
\begin{align*}
(d_S(u)-1)^2+(d_S(v)+1)^2-d_S(u)^2-d_S(v)^2
=2\bigl(d_S(v)-d_S(u)+1\bigr)<0,
\end{align*}
a contradiction. Hence the degrees in each part differ by at most
one. Thus, Lemma~\ref{lem2.4} holds.
\end{proof}

\section{Two packing bounds}

We establish two lower bounds for $\nu(G)$ in this section. The first comes from a packing that uses every $AD$-edge, while
the second gives a bound in terms of a prescribed number $x$
of $ABC$-triangles. When the bound in Lemma~\ref{lem3.1} falls
short of $\frac{5}{6} L$, a suitable choice of $x$ in Lemma~\ref{lem3.2} may
still yield the required estimate.

For the construction in this section, write $A:=\{A_0,\ldots,A_{a-1}\}$, $B:=\{B_0,\ldots,B_{b-1}\}$,
$C:=\{C_0,\ldots,C_{c-1}\}$ and $D:=\{D_0,\ldots,D_{d-1}\}$.

\subsection{A packing using every $AD$-edge}

\begin{lemma}\label{lem3.1}
 Let $G=K_{a,b,c,d}$ with $a\leq c+d$. Then
$\nu(G)\geq ad+\min\{bc,ak\}$, where $k:=\left\lfloor\frac{b+c-d}{2}\right\rfloor$.
\end{lemma}

\begin{proof}
Set $x:=\min\{bc,ak\}$. We first construct $x$ edge-disjoint
$ABC$-triangles and then find, among the unused $AB$- and
$AC$-edges, a bipartite graph $R_0$ between $A$ and
$B\cup C$ such that \(d_{R_0}(u)=d\) for every $u\in A$
and \(\Delta(R_0)\le d\).

\medskip

\noindent {\bf Case 1.} $x=ak<bc$.

\medskip

Let $r:=b+c-2k$. Since $k=\left\lfloor\frac{b+c-d}{2}\right\rfloor$, we have $r\in\{d,d+1\}$.

\medskip

\noindent {\bf Claim~3.1.} {$ak\geq b(a-r)$.}

\medskip

\begin{proof} 
Note that $a\leq c+d$, $c\geq d$ and $b\leq c+d$.
If $r=d$, then
\begin{align*}
2(ak-b(a-r))
&=2\bigl(ak-b(a-d)\bigr)\\
 &=2bd-a(b+d-c)\\
 &\geq2bd-(c+d)(b+d-c)\\
 &=(c-d)(c+d-b)\ge0.
\end{align*}
If $r=d+1$, then
\begin{align*}
2(ak-b(a-r))
&=2\bigl(ak-b(a-d-1)\bigr)\\
 &=2b(d+1)-a(b+d+1-c)\\
 &\geq2b(d+1)-(c+d)(b+d+1-c)\\
 &=(c-d)(c+d-b)+(2b-c-d)\geq0.
\end{align*}
Thus, in either case, Claim~3.1 holds.
\end{proof}

\medskip

\noindent {\bf Claim~3.2.}
There exists a spanning subgraph $S\subseteq K_{B,C}$ such that $|E(S)|=ak$ and $\delta(S)\geq a-r$.

\medskip

\begin{proof}
Since $ak<bc$, Lemma~\ref{lem2.4} gives a spanning subgraph
$S$ of $K_{B,C}$ with $ak$ edges such that the degrees within each part differ by at most one. Thus
\begin{align*}
 \delta(S)\geq
\min\left\{\left\lfloor\frac{ak}{b}\right\rfloor,
    \left\lfloor\frac{ak}{c}\right\rfloor\right\}
  =\left\lfloor\frac{ak}{b}\right\rfloor\geq a-r.
\end{align*}
Here the equality follows from $b\geq c$, and the last inequality
follows from Claim~3.1 and the integrality of $a-r$.
\end{proof}

\medskip

Since $\Delta(S)\le b\le a$, K\"onig's edge-coloring theorem gives a
proper edge-coloring of $S$ with $a$ colors. By Lemma~\ref{lem2.3}, we may choose the coloring so that its color classes differ in size by at most one. As $|E(S)|=ak$, every color class has exactly $k$ edges.  Identify the $a$ colors with the vertices $A_0,A_1,\ldots,A_{a-1}$ of $A$.  An edge $B_iC_j$ colored $A_h$
forms the triangle $A_hB_iC_j$. Since the edge-coloring of $S$ is proper, distinct edges incident with the same vertex receive different colors. Thus the $ak$ edges of $S$ give $ak$ edge-disjoint $ABC$-triangles.

Let $U$ be the bipartite graph with parts $A$ and $B\cup C$
whose edges are the $AB$- and $AC$-edges  not used by the
$ak$ $ABC$-triangles constructed from the edge-coloring of $S$. For each $u\in A$,  $d_{U}(u)=b+c-2k=r$. By Claim~3.2, $d_U(v)=a-d_S(v)\leq r$ for each $v\in B\cup C$.
If $r=d$, then we take $R_0=U$. If $r=d+1$, use K\"onig's edge-coloring theorem to color $U$ properly with $d+1$ colors. Every vertex of degree $d+1$ is
incident with exactly one edge of each color. Thus, for any color
class $E_i$, the graph $R_0:=U-E_i$ satisfies
$d_{R_0}(u)=d$ for every $u\in A$ and $\Delta(R_0)\leq d$.

\medskip

\noindent {\bf Case 2.} $x=bc\leq ak$.

\medskip

Since $c\leq b\leq a$, König's edge-coloring theorem gives
a proper edge-coloring of $K_{B,C}$ with $a$ colors.
By Lemma~\ref{lem2.3}, we may choose the coloring so that every color
class has size at most $\left\lceil\frac{bc}{a}\right\rceil\leq k$.
Identify the colors with the vertices $A_0,\ldots,A_{a-1}$
of $A$. For each edge $B_iC_j$ colored $A_h$, take the
triangle $A_hB_iC_j$. Then these $bc$ edges yield $bc$ pairwise edge-disjoint $ABC$-triangles.

Let $U$ be the bipartite graph with parts $A$ and $B\cup C$
whose edges are the $AB$- and $AC$-edges not used by these
triangles. For any $u\in A$, the corresponding color class has
size at most $k$, so $d_U(u)\geq b+c-2k\geq d$.
For each $v\in B$, properness of the coloring gives
$d_U(v)=a-c\leq d$. Similarly, $d_U(v)=a-b\leq d$
for each $v\in C$. For each $u\in A$, choose any $d$ edges of $U$ incident
with $u$, and let $R_0$ consist of all the chosen edges.
Then we can also obtain a bipartite graph $R_0$ such that $d_{R_0}(u)=d$ for any $u\in A$ and $d_{R_0}(v)\leq d$ for each $v\in B\cup C$.

\bigskip

In both cases, K\"onig's edge-coloring theorem gives a proper
edge-coloring of $R_0$ with $d$ colors.
Identify the $d$ colors with the vertices $D_0,D_1,\ldots,D_{d-1}$ of $D$. An edge $A_hv\in E(R_0)$ colored $D_j$ forms the triangle $A_hvD_j$. Since the edge-coloring of $R_0$ is proper and each vertex of $A$ has degree $d$ in $R_0$, we obtain exactly  $ad$ additional edge-disjoint $ABD$-triangles and $ACD$-triangles.

Let $\mathcal P$ consist of these triangles together with
the $x$ previously constructed $ABC$-triangles. The
triangles in $\mathcal P$ are pairwise edge-disjoint:
the edges of $R_0$ were unused by the $ABC$-triangles,
and properness of the coloring prevents two newly added
triangles from sharing an edge incident with $D$.
Moreover, every vertex of $A$ has degree $d$ in $R_0$,
so every color appears exactly once at each vertex of $A$.
Thus every $AD$-edge belongs to a triangle in
$\mathcal P$, and $|\mathcal P|=x+ad=ad+\min\{bc,ak\}$. It follows that $\nu(G)\geq |\mathcal P|=ad+\min\{bc,ak\}$.
This proves Lemma~\ref{lem3.1}.
\end{proof}

\subsection{A packing with a prescribed number of $ABC$-triangles}

After selecting $x$ edge-disjoint $ABC$-triangles,
we use the edges left in $G[A\cup B\cup C]$ to
construct further triangles containing a vertex of $D$.
The number of remaining edges is determined by $x$,
whereas the maximum degree of the resulting
graph may depend on the choice of triangles.
By balancing the number of selected triangles at the vertices
of each part, we can bound this maximum degree and hence obtain a 
lower bound on the number
of additional triangles containing a vertex of $D$.

For each integer $x\in\{0,1,\ldots,bc\}$, define
\begin{align*}  
 &e_x :=a(b+c)+bc-3x,\\
 &\Delta_x :=\max\left\{
 b+c-2\left\lfloor\frac{x}{a}\right\rfloor,
 a+c-2\left\lfloor\frac{x}{b}\right\rfloor,
 a+b-2\left\lfloor\frac{x}{c}\right\rfloor
 \right\},\\
 &M_x :=x+\min\left\{
 e_x,\left\lceil\frac{d e_x}{\Delta_x+1}\right\rceil
 \right\},\\
 &M^*(a,b,c,d) :=\max_{\substack{x\in\mathbb Z\\0\le x\le bc}}M_x.
\end{align*}

\begin{lemma}\label{lem3.2}
Let $G=K_{a,b,c,d}$ with
$a\geq b\geq c\geq d\geq1$.  Then $\nu(G)\geq M^*(a,b,c,d)$.
\end{lemma}

\begin{proof}
Let $x$ be an integer in  $[0,bc]$. By Lemma~\ref{lem2.4}, choose an $x$-edge spanning subgraph $S\subseteq K_{B,C}$ with degrees differing by at most one in each part. Then $\Delta(S)\leq \max\left\{\left\lceil\frac{x}{b}\right\rceil,\left\lceil\frac{x}{c}\right\rceil\right\} \leq b\le a$. It follows from K\"onig's edge-coloring theorem that $S$ has a proper edge-coloring with $a$ colors. By Lemma~\ref{lem2.3}, we may choose this coloring so that every color class
has size either $\left\lfloor\frac{x}{a}\right\rfloor$ or $\left\lceil\frac{x}{a}\right\rceil$. Identify the $a$ colors with the vertices $A_0,A_1,\ldots,A_{a-1}$ of $A$.  An edge $uv\in E(S)$ colored $A_j$ forms the triangle $A_juv$. Since $|E(S)|=x$, we obtain
$x$ edge-disjoint $ABC$-triangles. Let $H$ be the graph on $A\cup B\cup C$ consisting of all edges not
used by the $x$ $ABC$-triangles constructed above. Then $|E(H)|=a(b+c)+bc-3x=e_x$.

For $0\leq i<a$, let $t_i$ be the size of the color class
corresponding to $A_i$. Since $t_i\geq\left\lfloor\frac{x}{a}\right\rfloor$,
$d_H(A_i)=b+c-2t_i\leq b+c-2\left\lfloor\frac{x}{a}\right\rfloor$.
For each $u\in B$, every edge of $S$ incident with $u$ removes one $AB$-edge
and one $BC$-edge. By Lemma~\ref{lem2.4}, we have $d_H(u)=a+c-2d_S(u)\leq a+c-2\left\lfloor\frac{x}{b}\right\rfloor$.
Similarly, for $v\in C$, $d_H(v)\leq a+b-2\left\lfloor\frac{x}{c}\right\rfloor$.
Consequently, $\Delta(H)\leq\Delta_x$. By Vizing's theorem, $H$ has a proper edge-coloring with at most $Q:=\Delta_x+1$ colors.

If $d<Q$, then the $d$ largest color classes contain at least $\left\lceil\frac{d e_x}{Q}\right\rceil$
edges in total, since their average size is at least $e_x/Q$. If $d\geq Q$, we retain all $e_x$ edges.  Thus, in either case, we obtain at least $\min\left\{e_x,\left\lceil\frac{d e_x}{\Delta_x+1}\right\rceil\right\}$
edges lying in at most $d$ color classes. Assign a distinct vertex of $D$ to each retained color class.  An edge $uv$ in the class assigned $D_j$ forms the triangle $D_juv$. Each color class is a matching,
so the resulting triangles are pairwise edge-disjoint. Each new triangle has exactly one edge in $G[A\cup B\cup C]$, and that edge belongs to $H$. Hence no new
triangle shares an edge with any of the original $x$ triangles.

The resulting packing has size at least $M_x$. Maximizing over all
integers $x$ with $0\leq x\leq bc$ gives
$\nu(G)\geq M^*(a,b,c,d)$, as required.
\end{proof}

\section{Proof of Theorem~\ref{thm1.7}}

Throughout this section, let $G=K_{a,b,c,d}$, where
$a\geq b\geq c\geq d\geq1$, $a+b+c+d\geq6$ and $a\leq b+c$.
Our aim is to prove that $\nu(G)\geq\frac{5}{6} L$.
We first consider the case
$a>c+d$. For $a\leq c+d$, we use the packing bounds
established in Section~3 and distinguish between
$c\geq6$ and $c\leq5$.

\subsection{The case $a>c+d$}

\begin{lemma}\label{lem4.1}
Suppose $G=K_{a,b,c,d}$  with $a\leq b+c$ and $a>c+d$. Then $\nu(G)\geq \frac{5}{6}L$.
\end{lemma}

\begin{proof}
If $a=b$, then Lemma~\ref{lem2.2}(iii) gives $\nu(G)\geq bc+bd=bc+ad=L$.
Otherwise, $a\ge b+1$, so Lemma~\ref{lem2.2}(ii) gives $\nu(G)\geq L-d$.
It therefore suffices to show that $L\geq 6d$, apart from one
small case that we handle directly.

Since $a\geq c+d+1$ and $a\le b+c$, we have $b\geq d+1$.
If $d\geq2$, then, using $c\geq d$, $L=ad+bc\ge d(c+d+1)+c(d+1)\ge 3d^2+2d\ge 6d$.
Suppose $d=1$. If $c\geq2$, then $L=a+bc\ge(c+2)+2c\ge8>6$.
If $c=1$, the assumptions $a>b$ and $a\leq b+c$ give
$a=b+1$. Hence $L=2b+1\geq6$ whenever $b\geq3$.

The only remaining case is $(a,b,c,d)=(3,2,1,1)$. For this graph, label the four parts as
$A=\{A_1,A_2,A_3\}$, $B=\{B_1,B_2\}$,
$C=\{C_1\}$, and $D=\{D_1\}$.
Note that $L=5$, and $ A_1B_2C_1$, $A_3B_1C_1$, $A_1B_1D_1$, $
A_3B_2D_1$ and $A_2C_1D_1$
are five pairwise edge-disjoint triangles. Thus
$\nu(G)\geq5\geq \frac{5}{6}L$. \end{proof}

\subsection{The case $a\leq c+d$}

To apply Lemma~\ref{lem3.2}, we choose $x$ close to $a(b+c-d)/2$.
This simplifies the expression for $e_x$ and keeps the degree
bound $\Delta_x$ close to $d$. Put
\begin{align*}
 s:=b+c-d,\qquad k:=\left\lfloor\frac{s}{2}\right\rfloor,
 \qquad \varepsilon:=s-2k\in\{0,1\}.
\end{align*} 
For the even and odd cases, respectively, we use
\begin{align*}
 x_\mathrm{e}:=ak,\qquad x_\mathrm{o}:=a\left\lceil\frac{s}{2}\right\rceil.
\end{align*} 
For comparison, write $R:=ad+\min\{bc,ak\}$ for the lower bound
in Lemma~\ref{lem3.1}.

\begin{lemma}\label{lem4.2}
Let $G=K_{a,b,c,d}$ with $a\le c+d$.
\begin{itemize}
\item[$($i$)$] If $s$ is even and $x_\mathrm{e}\leq bc$, then $\Delta_{x_\mathrm{e}}\leq d+1$
and
$e_{x_\mathrm{e}}=L-x_\mathrm{e}$.
Consequently, Lemma~\ref{lem3.2} gives
\begin{align*}
\nu(G)\geq
x_\mathrm{e}+
\left\lceil
\frac{d(L-x_\mathrm{e})}{d+2}
\right\rceil.
\end{align*}
\item[$($ii$)$] If $s$ is odd and $x_{\mathrm{o}}\le bc$, then
$\Delta_{x_{\mathrm{o}}}\leq d$
and
$e_{x_{\mathrm{o}}}=L-x_{\mathrm{o}}-a$.
Consequently, Lemma~\ref{lem3.2} gives
\begin{align*}
\nu(G)\geq
x_{\mathrm{o}}+
\left\lceil
\frac{d(L-x_{\mathrm{o}}-a)}{d+1}
\right\rceil.
\end{align*}
\end{itemize}
\end{lemma}

\begin{proof}
Suppose first that $s$ is even and $x_\mathrm{e}\leq bc$. Then $x_\mathrm{e}=\frac{as}{2}$ and
$\left\lfloor\frac{x_\mathrm{e}}{a}\right\rfloor=\frac{s}{2}$.
We estimate  $\Delta_{x_\mathrm{e}}$ and $e_{x_\mathrm{e}}$ in Lemma~\ref{lem3.2}.
For the first term in $\Delta_{x_\mathrm{e}}$,
\begin{align}
b+c-2\left\lfloor\frac{x_\mathrm{e}}{a}\right\rfloor
=b+c-s=d.
\tag{4.1}\label{eq4.1}
\end{align}
For the second term in $\Delta_{x_\mathrm{e}}$, we have
\begin{align*}
2x_\mathrm{e}-b(a+c-d)
=a(b+c-d)-b(a+c-d)
=(a-b)(c-d)\geq0.
\end{align*}
It follows that $\frac{2x_\mathrm{e}}{b}\geq a+c-d$.
Then $a+c-2\left\lfloor\frac{x_\mathrm{e}}{b}\right\rfloor
<a+c-\frac{2x_\mathrm{e}}{b}+2\
\leq d+2$.
Therefore,
\begin{align}
a+c-2\left\lfloor\frac{x_\mathrm{e}}{b}\right\rfloor
\leq d+1.
\tag{4.2}\label{eq4.2}
\end{align}
Similarly,
\begin{align}
a+b-2\left\lfloor\frac{x_\mathrm{e}}{c}\right\rfloor
\leq d+1.
\tag{4.3}\label{eq4.3}
\end{align}
Combining~\eqref{eq4.1},~\eqref{eq4.2} and~\eqref{eq4.3}, we obtain 
\begin{align}
\Delta_{x_\mathrm{e}}\le d+1.
\tag{4.4}\label{eq4.4}
\end{align}
Since $2x_e=as$, we have $e_{x_e}=L+as-3x_e=L-x_e$.
By Lemma~\ref{lem3.2} and~\eqref{eq4.4}, we obtain
\begin{align*}
\nu(G)
\geq
x_e+
\min\left\{
e_{x_e},
\left\lceil
\frac{de_{x_e}}{\Delta_{x_e}+1}
\right\rceil
\right\}
\geq
x_e+
\left\lceil
\frac{de_{x_e}}{d+2}
\right\rceil
=
x_e+
\left\lceil
\frac{d(L-x_e)}{d+2}
\right\rceil.
\end{align*}
This proves part (i).

Now suppose $s$ is odd and $x_\mathrm{o}\leq bc$. Then $x_\mathrm{o}=\frac{a(s+1)}{2}$ and $\left\lfloor\frac{x_{\mathrm{o}}}{a}\right\rfloor
=\frac{s+1}{2}.$
We
estimate  $\Delta_{x_\mathrm{o}}$ and $e_{x_\mathrm{o}}$ in the same way.
For the first term in $\Delta_{x_\mathrm{o}}$,
\begin{align}
b+c-2\left\lfloor\frac{x_{\mathrm{o}}}{a}\right\rfloor
=b+c-(s+1)=d-1.
\tag{4.5}\label{eq4.5}
\end{align}
Moreover, 
\begin{align*}
2x_{\mathrm{o}}-b(a+c-d+1)
=a(b+c-d+1)-b(a+c-d+1)
=(a-b)(c-d+1)\geq0.
\end{align*}
Thus
$\frac{2x_{\mathrm{o}}}{b}\geq a+c-d+1$.
We obtain
$a+c-2\left\lfloor\frac{x_\mathrm{o}}{b}\right\rfloor
<a+c-\frac{2x_{\mathrm{o}}}{b}+2
\leq d+1$.
Thus,
\begin{align}
a+c-2\left\lfloor\frac{x_\mathrm{o}}{b}\right\rfloor
\leq d.
\tag{4.6}\label{eq4.6}
\end{align}
Similarly,
\begin{align}
a+b-2\left\lfloor\frac{x_{\mathrm{o}}}{c}\right\rfloor
\leq d.
\tag{4.7}\label{eq4.7}
\end{align}
Combining~\eqref{eq4.5},~\eqref{eq4.6} and~\eqref{eq4.7}, we obtain
\begin{align}
\Delta_{x_{\mathrm{o}}}\leq d.
\tag{4.8}\label{eq4.8}
\end{align}
Since $2x_{\mathrm{o}}=a(s+1)$, the definition of $e_x$ gives
$e_{x_{\mathrm{o}}}
=L+as-3x_{\mathrm{o}}
=L-x_{\mathrm{o}}-a$.
By Lemma~\ref{lem3.2} and~\eqref{eq4.8}, we obtain
\begin{align*}
\nu(G)
\geq
x_{\mathrm{o}}+
\min\left\{
e_{x_{\mathrm{o}}},
\left\lceil
\frac{de_{x_{\mathrm{o}}}}{\Delta_{x_{\mathrm{o}}}+1}
\right\rceil
\right\}
\geq
x_{\mathrm{o}}+
\left\lceil
\frac{de_{x_{\mathrm{o}}}}{d+1}
\right\rceil
=
x_{\mathrm{o}}+
\left\lceil
\frac{d(L-x_{\mathrm{o}}-a)}{d+1}
\right\rceil.
\end{align*}
This proves part (ii) and completes the proof of Lemma~\ref{lem4.2}.
\end{proof}

To compare the bounds in Lemmas~\ref{lem3.1} and~\ref{lem4.2} with $\frac{5}{6} L$,
define
\begin{align}
F_R &:= 6R-5L, \tag{4.9}\label{eq4.9}\\
F_\mathrm{e} &:= (d-10)L+12x_\mathrm{e}, \tag{4.10}\label{eq4.10}\\
F_\mathrm{o} &:= (d-5)L+6x_\mathrm{o}-6ad. \tag{4.11}\label{eq4.11}
\end{align}
The signs of these quantities give the following sufficient conditions.

\begin{corollary}\label{cor4.3}
Assume $a\leq c+d$. Then $\nu(G)\ge\frac{5}{6}L$ if at
least one of the following conditions holds:
\begin{itemize}
\item[$($i$)$] $F_R\geq0$;
\item[$($ii$)$] $s$ is even, $x_\mathrm{e}\leq bc$, and $F_\mathrm{e}\geq0$;
\item[$($iii$)$] $s$ is odd, $x_\mathrm{o}\leq bc$, and $F_\mathrm{o}\geq0$.
\end{itemize}

\end{corollary}

\begin{proof}
By Lemma~\ref{lem3.1},
\begin{align*}
\nu(G)-\frac{5}{6}L
\geq ad+\min\{bc,ak\}-\frac{5}{6}L
= R-\frac{5}{6}L
=\frac{F_R}{6}.
\end{align*}
If $F_R\ge0$, this proves (i).

If $s$ is even and $x_\mathrm{e}\leq bc$, then Lemma~\ref{lem4.2}(i) gives
\begin{align*}
\nu(G)-\frac{5}{6}L
&\geq x_\mathrm{e}+\frac{d(L-x_\mathrm{e})}{d+2}-\frac{5}{6}L
=\frac{F_\mathrm{e}}{6(d+2)}.
\end{align*}
If $F_\mathrm{e}\geq0$, this proves (ii).

Similarly, if $s$ is odd and $x_{\mathrm{o}}\leq bc$, then Lemma~\ref{lem4.2}(ii) gives
\begin{align*}
\nu(G)-\frac{5}{6}L
&\geq x_{\mathrm{o}}+\frac{d(L-x_{\mathrm{o}}-a)}{d+1}-\frac{5}{6}L
=\frac{F_{\mathrm{o}}}{6(d+1)}.
\end{align*}
If $F_\mathrm{o}\ge0$, this proves (iii). Thus, Corollary~\ref{cor4.3} holds.
\end{proof}

\medskip

We now distinguish two cases according to the value
of $c$. We first consider $c\geq6$. Corollary~\ref{cor4.3} settles all except 13 cases. For each of these 13 cases, we apply Lemma~\ref{lem3.2} with a suitable choice of $x$.

\begin{lemma}\label{lem4.4}
Let $G=K_{a,b,c,d}$ with $a\leq c+d$ and $c\geq6$.
Then $\nu(G)\geq\frac{5}{6}L$.
\end{lemma}

\begin{proof}
By Corollary~\ref{cor4.3}(i), we may assume that $F_R<0$. Then $ak<bc$,
since otherwise $R=L$ and hence $F_R=L>0$. If $s$ is even, then
$x_\mathrm{e}=ak<bc$.

Suppose that $s$ is odd. We claim that $x_\mathrm{o}\leq bc$.
Otherwise, $ak=x_\mathrm{o}-a\geq bc-a+1$, and hence
\begin{align*}
  F_R=6(ad+ak)-5L\geq bc+(d-6)a+6.
\end{align*}
The right-hand side is positive if $d\geq6$. If $d\leq5$, then
$bc\geq c^2$ and $a\leq c+d$ give
\begin{align*}
  bc+(d-6)a+6\geq c^2-(6-d)(c+d)+6
  =(c-6)(c+d)+d^2+6>0.
\end{align*}
In either case we obtain a contradiction. Thus $x_\mathrm{o}\leq bc$.

\medskip

\noindent\textbf{Case 1. $c\geq 8$.}

\medskip

If $s$ is even,  then~\eqref{eq4.10} gives
$F_e=a\bigl(6b+6c+d(d-16)\bigr)+(d-10)bc$.
Note that
\begin{align*}
6b+6c+d(d-16)
\geq 12c+d(d-16)
\geq (d-8)^2+32>0.
\end{align*}
Using $a\ge b$ and $b\ge c$, we obtain
\begin{align*}
\frac{F_e}{b}
& \geq \bigl(6c+6c+d(d-16)\bigr)+(d-10)c \\
& = (d+2)c+d(d-16) \\
& \geq 8(d+2)+d(d-16) \\
& =(d-4)^2.
\end{align*}
Thus $F_e\geq0$. By Corollary~\ref{cor4.3}(ii), $\nu(G)\geq\frac{5}{6}L$.

If $s$ is odd, then~\eqref{eq4.11} gives
$F_{\mathrm{o}}
=a\bigl(3b+3c+3+d(d-14)\bigr)+(d-5)bc.$
Note that
\begin{align*}
3b+3c+3+d(d-14)
\ge6c+3+d(d-14)
\ge(d-7)^2+2>0.
\end{align*}
Using $a\ge b$ and $b\ge c$, we obtain
\begin{align*}
\frac{F_{\mathrm{o}}}{b}
& \geq 3b+3c+3+d(d-14)+cd-5c \\
& \ge(d+1)c+d(d-14)+3 \\
& \geq 8(d+1)+d(d-14)+3 \\
& =(d-3)^2+2.
\end{align*}
Thus $F_o>0$. By Corollary~\ref{cor4.3}(iii), $\nu(G)\geq\frac{5}{6}L$. Hence, Lemma~\ref{lem4.4} holds for $c\ge 8$.

\medskip

\noindent\textbf{Case 2. $c\in\{6,7\}$.}

\medskip

First, we count all quadruples $(a,b,c,d)$ satisfying
$c\in\{6,7\}$, $1\leq d\leq c$ and
$c\leq b\leq a\leq c+d$. For fixed $c$ and $d$, there are
$\binom{d+2}{2}$ choices for $(a,b)$. Thus the total number of quadruples is
\begin{align*}
\sum\limits_{d=1}^{6}\binom{d+2}{2}+
\sum\limits_{d=1}^{7}\binom{d+2}{2}
=83+119=202.
\end{align*}
Of these 202 quadruples, 175 satisfy $F_R\geq0$ and are covered by
Corollary~\ref{cor4.3}(i). We now identify the remaining 27 quadruples.

Recall that $s:=b+c-d$, $k:=\left\lfloor\frac{s}{2}\right\rfloor$  and $\varepsilon=s-2k\in\{0,1\}$. By the definition of $R$,
\begin{align*}
F_R=\min\{L,a(3b+3c-2d-3\varepsilon)-5bc\}.
\end{align*}
Since $L>0$ and $3b+3c-2d-3\varepsilon \geq 4c-3>0$, the condition $F_R<0$ is equivalent, within the above range, to
\begin{align}
b\leq a\leq
\min\left\{
c+d,\
\left\lfloor
\frac{5bc-1}{3b+3c-2d-3\varepsilon}
\right\rfloor
\right\}.
\tag{4.12}\label{eq4.12}
\end{align}
As $b\leq c+d$, this interval is nonempty if and only if $b(3b+3c-2d-3\varepsilon)\leq 5bc-1$. Since $b>0$ and \(3b-2c-2d-3\varepsilon\) is an integer, this is equivalent to
\begin{align}
3b<2c+2d+3\varepsilon.
\tag{4.13}\label{eq4.13}
\end{align}
For each $c\in\{6,7\}$ and $1\leq d\leq c$, condition~\eqref{eq4.13}, together with the parity condition on $\varepsilon$, determines the possible values of $b$. Then the corresponding values of $a$ can be given by~\eqref{eq4.12}. This yields exactly the 27 quadruples 
summarized in Table~\ref{tab1}. 

Of these 27 quadruples, 14 satisfy $F_{\mathrm e}\geq0$ if $s$ is even, or $F_{\mathrm o}\geq 0$ if $s$ is odd.
The corresponding choices $x_{\mathrm e}$ and $x_{\mathrm o}$
are at most $bc$, so Corollary~\ref{cor4.3}(ii) and (iii) settle these 14 cases.
The remaining 13 quadruples, identified by the last column
of Table~\ref{tab1}, are listed in Table~\ref{tab2}. For each
quadruple, Table~\ref{tab2} gives an integer $x$ with
$0\leq x\leq bc$ and the corresponding values of $e_x$, $\Delta_x$ and $M_x$. In every case, Lemma~\ref{lem3.2} gives
$\nu(G)\geq M_x\geq\left\lceil\frac{5}{6}L\right\rceil$.
This completes the proof of Lemma~\ref{lem4.4}.
\end{proof}

\begin{table}
\centering
\small
\renewcommand{\arraystretch}{1.15}
\caption{The cases with $F_R<0$ for $c\in\{6,7\}$.
}
\label{tab1}
\medskip
\begin{tabular}{ccccc}
\toprule
$(c,d)$
& $b$
& $a$ with $F_R<0$
& $F_\mathrm{e}$ or $F_\mathrm{o}$
& Remaining $a$\\
\midrule
$(6,3)$ & $6$ & $6$
& $F_{\mathrm{o}}=6a-72$ & $6$\\
$(6,4)$ & $6$ & $6$
& $F_\mathrm{e}=24a-216$ & $6$\\
$(6,4)$ & $7$ & $7$
& $F_{\mathrm{o}}=2a-42$ & $7$\\
$(6,5)$ & $6$ & $6,7$
& $F_{\mathrm{o}}=-6a$ & $6,7$\\
$(6,5)$ & $7$ & $7$
& $F_\mathrm{e}=23a-210$ & $7$\\
$(6,5)$ & $8$ & $8$
& $F_{\mathrm{o}}=0$ & $\varnothing$\\
$(6,6)$ & $6$ & $6,7$
& $F_\mathrm{e}=12a-144$ & $6,7$\\
$(6,6)$ & $7$ & $7,8$
& $F_{\mathrm{o}}=42-6a$ & $8$\\
\midrule
$(7,3)$ & $7$ & $7$
& $F_{\mathrm{o}}=12a-98$ & $7$\\
$(7,4)$ & $7$ & $7$
& $F_\mathrm{e}=36a-294$ & $7$\\
$(7,4)$ & $8$ & $8$
& $F_{\mathrm{o}}=8a-56$ & $\varnothing$\\
$(7,5)$ & $7$ & $7,8$
& $F_{\mathrm{o}}=0$ & $\varnothing$\\
$(7,6)$ & $7$ & $7,8$
& $F_e=24a-196$ & $7,8$\\
$(7,6)$ & $8$ & $8,9$
& $F_{\mathrm{o}}=56$ & $\varnothing$\\
$(7,7)$ & $7$ & $7,8,9$
& $F_{\mathrm{o}}=98-4a$ & $\varnothing$\\
$(7,7)$ & $8$ & $8,9$
& $F_\mathrm{e}=27a-168$ & $\varnothing$\\
$(7,7)$ & $9$ & $9,10$
& $F_{\mathrm{o}}=2a+126$ & $\varnothing$\\
\bottomrule
\end{tabular}
\end{table}

\begin{table}
\centering
\small
\renewcommand{\arraystretch}{1.15}
\caption{The remaining 13 cases in Lemma~\ref{lem4.4} settled by Lemma~\ref{lem3.2}.}
\label{tab2}
\medskip
\begin{tabular}{crrrrrr}
\toprule
$(a,b,c,d)$
&$L$
& $\left\lceil\frac{5}{6}L\right\rceil$
& $x$
& $e_x$
& $\Delta_x$
& $M_x$\\
\midrule
$(6,6,6,3)$ & $54$ & $45$ & $30$ & $18$ & $2$ & $48$\\
$(6,6,6,4)$ & $60$ & $50$ & $24$ & $36$ & $4$ & $53$\\
$(7,7,6,4)$ & $70$ & $59$ & $36$ & $25$ & $3$ & $61$\\
$(6,6,6,5)$ & $66$ & $55$ & $24$ & $36$ & $4$ & $60$\\
$(7,6,6,5)$ & $71$ & $60$ & $30$ & $30$ & $4$ & $60$\\
$(7,7,6,5)$ & $77$ & $65$ & $30$ & $43$ & $5$ & $66$\\
$(6,6,6,6)$ & $72$ & $60$ & $18$ & $54$ & $6$ & $65$\\
$(7,6,6,6)$ & $78$ & $65$ & $24$ & $48$ & $6$ & $66$\\
$(8,7,6,6)$ & $90$ & $75$ & $35$ & $41$ & $5$ & $76$\\
$(7,7,7,3)$ & $70$ & $59$ & $42$ & $21$ & $2$ & $63$\\
$(7,7,7,4)$ & $77$ & $65$ & $35$ & $42$ & $4$ & $69$\\
$(7,7,7,6)$ & $91$ & $76$ & $28$ & $63$ & $6$ & $82$\\
$(8,7,7,6)$ & $97$ & $81$ & $35$ & $56$ & $6$ & $83$\\
\bottomrule
\end{tabular}
\end{table}

It remains to consider the case $c\leq 5$. If $c=1$, there is only one admissible quadruple.  For $2\leq c\leq5$, we first apply Corollary~\ref{cor4.3}(i) and Lemma~\ref{lem3.2}
and then give explicit packings for
the remaining cases.
\begin{lemma}\label{lem4.5}
Let $G=K_{a,b,c,d}$ with $a\leq c+d$ and $c\leq5$.
Then $\nu(G)\geq \frac{5}{6}L$.
\end{lemma}

\begin{proof}
Write the four partite sets of $G$ as
$A:=\{A_1,\ldots,A_a\}$, $B:=\{B_1,\ldots,B_b\}$,
$C:=\{C_1,\ldots,C_c\}$, and $D:=\{D_1,\ldots,D_d\}$. If $c=1$, then $(a,b,c,d)=(2,2,1,1)$. There exist four edge-disjoint triangles $A_1B_1C_1$, $A_1B_2D_1$, $A_2B_1D_1$ and $A_2B_2C_1$. Then $\nu(G)\geq 4=L$.

We may assume $2 \leq c\leq 5$. The number of quadruples satisfying $2\leq c\leq5$, $1\leq d\leq c$ and $c\leq b \leq a\leq c+d$ is
\begin{align*}
\sum\limits_{c=2}^{5}\sum\limits_{d=1}^{c}\binom{d+2}{2}=117.
\end{align*}
Of these 117 quadruples, 95 satisfy $F_R\geq 0$ and are covered by Corollary~\ref{cor4.3}(i). As in Case~2 of the proof of Lemma~\ref{lem4.4}, conditions~\eqref{eq4.12} and~\eqref{eq4.13} yield exactly 22 quadruples.

For 10 of these quadruples,  Table~\ref{tab3} gives an admissible integer $x$ for which Lemma~\ref{lem3.2} yields $\nu(G)\geq M_x\geq\left\lceil \frac{5}{6}L\right\rceil$. For each of the remaining 12 quadruples, Table~\ref{tab4} identifies
an explicit packing $\mathcal P_i$ of size at least
$\left\lceil\frac{5}{6}L\right\rceil$. The triangles in each packing
are listed in Table~\ref{tab5} of the Appendix. Hence, Lemma~\ref{lem4.5} holds.
\end{proof}

\begin{table}[H]
\centering
\caption{The 10 cases in Lemma~\ref{lem4.5} settled by Lemma~\ref{lem3.2}.}
\label{tab3}
\medskip
\renewcommand{\arraystretch}{1.08}
\begin{tabular}{@{}c r r r r c r@{}}
\toprule
$(a,b,c,d)$
& $L$
& $\left\lceil\frac{5}{6}L\right\rceil$
& $x$
& $e_x$
& $\Delta_x$
& $M_x$\\

\midrule
$(3,3,3,3)$ & $18$ & $15$ &  $6$ & $9$ &$2$  & $15$ \\
$(4,4,4,3)$ & 28 & 24 & 12 & 12 &2 & 24 \\
$(4,4,4,4)$ & 32 & 27 &  8 & 24 &4 & 28 \\
$(5,5,5,3)$ & 40 & 34 & 20 & 15 &2 & 35 \\
$(5,5,5,4)$ & 45 & 38 & 15 & 30 &4 & 39 \\
$(5,5,5,5)$ & 50 & 42 & 15 & 30 &4 & 45 \\
$(6,6,5,4)$ & 54 & 45 & 25 & 21 &3 & 46 \\
$(6,6,5,5)$ & 60 & 50 & 20 & 36 &5 & 50 \\
$(7,5,5,5)$ & 60 & 50 & 21 & 32 &4 & 53 \\
$(7,7,5,5)$ & 70 & 59 & 28 & 35 &4 & 63 \\
\bottomrule
\end{tabular}
\end{table}
\vspace{5pt}

\begin{table}
\centering
\caption{The remaining 12 cases in Lemma~\ref{lem4.5} settled by explicit packings.}
\label{tab4}
\medskip
\renewcommand{\arraystretch}{1.08}
\begin{tabular}{@{}c r r c r@{}}
\toprule
$(a,b,c,d)$ & $L$ & $\left\lceil \frac{5}{6}L\right\rceil$
& Packing & Size \\
\midrule
$(2,2,2,1)$ &  6 &  5 & $\mathcal{P}_1$  &  5 \\
$(2,2,2,2)$ &  8 &  7 & $\mathcal{P}_2$  &  7 \\
$(3,3,2,2)$ & 12 & 10 & $\mathcal{P}_3$  & 10 \\
$(3,3,3,1)$ & 12 & 10 & $\mathcal{P}_4$  & 10 \\
$(3,3,3,2)$ & 15 & 13 & $\mathcal{P}_5$  & 13 \\
$(4,4,3,2)$ & 20 & 17 & $\mathcal{P}_6$  & 17 \\
$(4,3,3,3)$ & 21 & 18 & $\mathcal{P}_7$  & 18 \\
$(4,4,4,1)$ & 20 & 17 & $\mathcal{P}_8$  & 17 \\
$(5,4,4,3)$ & 31 & 26 & $\mathcal{P}_9$  & 26 \\
$(5,5,4,4)$ & 40 & 34 & $\mathcal{P}_{10}$ & 34 \\
$(6,5,4,4)$ & 44 & 37 & $\mathcal{P}_{11}$ & 37 \\
$(6,5,5,5)$ & 55 & 46 & $\mathcal{P}_{12}$ & 46 \\
\bottomrule
\end{tabular}
\end{table}

We are now ready to prove Theorem~\ref{thm1.7}.

\begin{proof}[Proof of Theorem~\ref{thm1.7}]
Let $G=K_{a,b,c,d}$, where
$a\geq b\geq c\geq d\geq 1$, $a+b+c+d\geq 6$, and $a\leq b+c$.
If $a>c+d$, the result follows from Lemma~\ref{lem4.1}.
If $a\leq c+d$, we apply Lemma~\ref{lem4.4} when $c\geq 6$
and Lemma~\ref{lem4.5} when $c\leq 5$. In every case,
$\nu(G)\geq \frac{5}{6}L$. This proves Theorem~\ref{thm1.7}.
\end{proof}

\section{Proof of Theorem~\ref{thm1.6}}

We first establish two bounds for $K_{t,t,t,1}$. For $t=2$ and $t=3$, these bounds will show that the constant $\frac{6}{5}$ in Theorem~\ref{thm1.6} is best possible.

\begin{proposition}\label{prop5.1}
For every positive integer $t$, $\tau(K_{t,t,t,1})=t^2+t$ and $\nu(K_{t,t,t,1})\leq t^2+\left\lfloor\frac t2\right\rfloor$.
\end{proposition}

\begin{proof}
Let $G=K_{t,t,t,1}$, with parts $A,B,C,D$, where
$|A|=|B|=|C|=t$ and $D=\{v\}$. By Lemma~\ref{lem2.1}, $\tau(G)\leq t^2+t$. For the reverse inequality, let $Z$ be a triangle hitting set.
Let $x$ be the number of edges of $Z$  with both ends in
$A\cup B\cup C$, and let $y$ be the number of edges of $Z$ incident
with $v$. 

There are $t^3$ triangles avoiding $v$, and each
edge counted by $x$ belongs to exactly $t$ of them. Thus $tx\geq t^3$, i.e., $x\geq t^2$. There are $3t^2$ triangles containing $v$. Each edge counted
by $x$ belongs to exactly one such triangle, while each edge counted
by $y$ belongs to exactly $2t$ of them. Hence
$x+2ty\geq 3t^2$, and
\begin{align*}
|Z|=x+y
=\left(1-\frac{1}{2t}\right)x
 +\frac{x+2ty}{2t}
\geq t^2+t.
\end{align*}
It follows that $\tau(G)=t^2+t$.

Now let $\mathcal P$ be a triangle packing in $G$.
Let $r$ and $q$ be the numbers of triangles in $\mathcal P$ avoiding and containing $v$, respectively. Each vertex of $A\cup B\cup C$
has degree $2t+1$ and thus belongs to at most $t$ triangles
of $\mathcal P$. Counting incidences between these vertices
and the triangles of $\mathcal P$ gives $3r+2q\leq 3t^2$.
Since each triangle containing $v$ uses two edges incident
with $v$, we also have $2q\leq 3t$.  Consequently,
$|\mathcal P|=r+q
\leq t^2+\frac q3
\leq t^2+\frac t2$.
Hence, $\tau(K_{t,t,t,1})=t^2+t$ and $\nu(K_{t,t,t,1})\leq t^2+\left\lfloor\frac t2\right\rfloor$. 
\end{proof}

\begin{proof}[Proof of Theorem~\ref{thm1.6}]
Let $G=K_{a,b,c,d}$ be a complete $4$-partite graph with $|V(G)|\geq 6$. 
For the case $a\leq b+c$, Theorem~\ref{thm1.7} gives
\(\nu(G)\geq \frac{5}{6}L\). Thus, together with Lemma~\ref{lem2.1}, we obtain $
\tau(G)\leq ad+bc=L\le\frac{6}{5}\nu(G)$. On the other hand, if $a\geq b+c+1$, Lemma~\ref{lem2.2}(i) gives $\tau(G)\leq\nu(G)$. Thus the inequality holds for every $G$ in Theorem~\ref{thm1.6}.

To show that the constant $\frac{6}{5}$ in Theorem~\ref{thm1.6}
is best possible, we consider the graphs $K_{2,2,2,1}$ and $K_{3,3,3,1}$.
By taking $t=2$ and $t=3$ in Proposition~\ref{prop5.1}, we have $\tau(K_{2,2,2,1})=6$ and
$\tau(K_{3,3,3,1})=12$, while $\nu(K_{2,2,2,1})\leq 5$ and
$\nu(K_{3,3,3,1})\leq 10$. The packings $\mathcal P_1$ and $\mathcal P_4$ in Table~\ref{tab5} give 5 and 10 edge-disjoint triangles in $K_{2,2,2,1}$ and $K_{3,3,3,1}$, respectively.
Thus, $\nu(K_{2,2,2,1})=5$ and
$\nu(K_{3,3,3,1})=10$.
It follows that both $K_{2,2,2,1}$ and $K_{3,3,3,1}$ satisfy that $\tau(G)=\frac{6}{5}\nu(G)$, which shows that the constant $\frac{6}{5}$ in Theorem~\ref{thm1.6} is best possible.
\end{proof}

\section*{Appendix}

Table~\ref{tab5} lists the triangle packings $\mathcal{P}_1,\ldots,\mathcal{P}_{12}$ referred to in Table~\ref{tab4}.

{\small
\begin{longtable}{@{}ll>{\raggedright\arraybackslash}p{0.70\textwidth}@{}}
\caption{Explicit triangle packings for the cases in Table~\ref{tab4}.}
\label{tab5}\\
\toprule
Packing & Type & Triangles\\
\midrule
\endfirsthead

\multicolumn{3}{c}{Table~\thetable\ (continued)}\\[3pt]
\toprule
Packing & Type & Triangles\\
\midrule
\endhead

\bottomrule
\endlastfoot

\(\mathcal P_1\) & \(ABC\) &
  \(A_1B_1C_1\), \(A_2B_2C_2\)\\
 & \(ABD\) & \(A_2B_1D_1\)\\
 & \(ACD\) & \(A_1C_2D_1\)\\
 & \(BCD\) & \(B_2C_1D_1\)\\
\addlinespace[0.6em]

\(\mathcal P_2\) & \(ABC\) & \(A_2B_1C_2\)\\
 & \(ABD\) & \(A_1B_1D_1\), \(A_2B_2D_2\)\\
 & \(ACD\) & \(A_1C_2D_2\), \(A_2C_1D_1\)\\
 & \(BCD\) & \(B_1C_1D_2\), \(B_2C_2D_1\)\\
\addlinespace[0.6em]

\(\mathcal P_3\) & \(ABC\) &
  \(A_1B_1C_2\), \(A_2B_2C_1\), \(A_3B_3C_2\)\\
 & \(ABD\) &
  \(A_1B_2D_1\), \(A_1B_3D_2\), \(A_2B_1D_2\), \(A_3B_1D_1\)\\
 & \(ACD\) & \(A_2C_2D_1\), \(A_3C_1D_2\)\\
 & \(BCD\) & \(B_2C_2D_2\)\\
\addlinespace[0.6em]

\(\mathcal P_4\) & \(ABC\) &
  \(A_1B_2C_1\), \(A_1B_3C_2\), \(A_2B_1C_2\),
  \(A_2B_3C_3\), \(A_3B_1C_1\), \(A_3B_2C_2\)\\
 & \(ABD\) & \(A_1B_1D_1\), \(A_3B_3D_1\)\\
 & \(ACD\) & \(A_2C_1D_1\)\\
 & \(BCD\) & \(B_2C_3D_1\)\\
\addlinespace[0.6em]

\(\mathcal P_5\) & \(ABC\) &
  \(A_1B_1C_1\), \(A_1B_2C_3\), \(A_2B_2C_2\),
  \(A_2B_3C_1\), \(A_3B_1C_3\), \(A_3B_3C_2\)\\
 & \(ABD\) & \(A_1B_3D_2\), \(A_2B_1D_1\)\\
 & \(ACD\) &
  \(A_1C_2D_1\), \(A_2C_3D_2\), \(A_3C_1D_2\)\\
 & \(BCD\) & \(B_1C_2D_2\), \(B_2C_1D_1\)\\
\addlinespace[0.6em]

\(\mathcal P_6\) & \(ABC\) &
  \(A_1B_1C_2\), \(A_1B_2C_3\), \(A_2B_2C_2\),
  \(A_2B_3C_1\), \(A_3B_2C_1\), \(A_3B_3C_3\),
  \(A_3B_4C_2\), \(A_4B_1C_1\), \(A_4B_4C_3\)\\
 & \(ABD\) &
  \(A_1B_3D_1\), \(A_2B_4D_2\), \(A_3B_1D_1\),
  \(A_4B_2D_2\)\\
 & \(ACD\) &
  \(A_1C_1D_2\), \(A_2C_3D_1\), \(A_4C_2D_1\)\\
 & \(BCD\) & \(B_1C_3D_2\)\\
\addlinespace[0.6em]

\(\mathcal P_7\) & \(ABC\) &
  \(A_1B_2C_1\), \(A_1B_3C_2\), \(A_2B_1C_2\),
  \(A_3B_2C_3\), \(A_4B_1C_1\), \(A_4B_3C_3\)\\
 & \(ABD\) &
  \(A_1B_1D_2\), \(A_2B_2D_1\), \(A_2B_3D_3\),
  \(A_3B_3D_1\), \(A_4B_2D_2\)\\
 & \(ACD\) &
  \(A_1C_3D_3\), \(A_2C_3D_2\), \(A_3C_1D_3\),
  \(A_3C_2D_2\), \(A_4C_2D_1\)\\
 & \(BCD\) & \(B_1C_3D_1\), \(B_2C_2D_3\)\\
\addlinespace[0.6em]

\(\mathcal P_8\) & \(ABC\) &
  \(A_1B_1C_4\), \(A_1B_3C_2\), \(A_1B_4C_1\),
  \(A_2B_1C_3\), \(A_2B_2C_2\), \(A_2B_4C_4\),
  \(A_3B_1C_2\), \(A_3B_2C_3\), \(A_3B_3C_1\),
  \(A_4B_2C_1\), \(A_4B_3C_4\), \(A_4B_4C_3\)\\
 & \(ABD\) & \(A_2B_3D_1\), \(A_3B_4D_1\)\\
 & \(ACD\) & \(A_1C_3D_1\), \(A_4C_2D_1\)\\
 & \(BCD\) & \(B_1C_1D_1\)\\
\addlinespace[0.6em]

\(\mathcal P_9\) & \(ABC\) &
  \(A_1B_2C_1\), \(A_1B_4C_2\), \(A_2B_1C_4\),
  \(A_2B_3C_3\), \(A_3B_1C_3\), \(A_3B_4C_4\),
  \(A_4B_2C_2\), \(A_4B_3C_1\), \(A_4B_4C_3\),
  \(A_5B_1C_2\), \(A_5B_2C_4\)\\
 & \(ABD\) &
  \(A_1B_1D_3\), \(A_2B_2D_1\), \(A_2B_4D_2\),
  \(A_3B_2D_3\), \(A_4B_1D_2\), \(A_5B_3D_2\),
  \(A_5B_4D_1\)\\
 & \(ACD\) &
  \(A_1C_3D_1\), \(A_1C_4D_2\), \(A_2C_2D_3\),
  \(A_3C_1D_1\), \(A_3C_2D_2\), \(A_4C_4D_1\),
  \(A_5C_3D_3\)\\
 & \(BCD\) & \(B_2C_3D_2\)\\
\addlinespace[0.6em]

\(\mathcal P_{10}\) & \(ABC\) &
  \(A_1B_1C_3\), \(A_1B_2C_1\), \(A_2B_3C_1\),
  \(A_2B_5C_3\), \(A_3B_1C_1\), \(A_3B_2C_4\),
  \(A_3B_4C_2\), \(A_4B_3C_4\), \(A_4B_4C_3\),
  \(A_4B_5C_2\), \(A_5B_2C_2\), \(A_5B_4C_4\)\\
 & \(ABD\) &
  \(A_1B_3D_1\), \(A_1B_4D_4\), \(A_2B_2D_4\),
  \(A_2B_4D_2\), \(A_3B_3D_3\), \(A_3B_5D_2\),
  \(A_4B_1D_3\), \(A_4B_2D_2\), \(A_5B_1D_4\),
  \(A_5B_5D_3\)\\
 & \(ACD\) &
  \(A_1C_2D_2\), \(A_1C_4D_3\), \(A_2C_2D_3\),
  \(A_2C_4D_1\), \(A_3C_3D_4\), \(A_4C_1D_4\),
  \(A_5C_1D_2\), \(A_5C_3D_1\)\\
 & \(BCD\) &
  \(B_1C_2D_1\), \(B_1C_4D_2\), \(B_2C_3D_3\),
  \(B_3C_2D_4\)\\
\addlinespace[0.6em]

\(\mathcal P_{11}\) & \(ABC\) &
  \(A_1B_1C_1\), \(A_1B_2C_4\), \(A_2B_1C_3\),
  \(A_2B_3C_2\), \(A_2B_4C_4\), \(A_3B_1C_4\),
  \(A_3B_2C_3\), \(A_3B_3C_1\), \(A_4B_2C_2\),
  \(A_4B_5C_1\), \(A_5B_4C_3\), \(A_5B_5C_4\),
  \(A_6B_4C_2\), \(A_6B_5C_3\)\\
 & \(ABD\) &
  \(A_1B_3D_2\), \(A_1B_4D_3\), \(A_1B_5D_1\),
  \(A_2B_2D_3\), \(A_2B_5D_2\), \(A_3B_4D_1\),
  \(A_3B_5D_4\), \(A_4B_1D_1\), \(A_4B_4D_4\),
  \(A_5B_1D_3\), \(A_5B_2D_2\), \(A_5B_3D_4\),
  \(A_6B_1D_2\), \(A_6B_2D_1\)\\
 & \(ACD\) &
  \(A_1C_3D_4\), \(A_2C_1D_1\), \(A_3C_2D_2\),
  \(A_4C_3D_2\), \(A_4C_4D_3\), \(A_5C_2D_1\),
  \(A_6C_1D_3\), \(A_6C_4D_4\)\\
 & \(BCD\) & \(B_1C_2D_4\)\\
\addlinespace[0.6em]

\(\mathcal P_{12}\) & \(ABC\) &
  \(A_1B_1C_3\), \(A_1B_4C_5\), \(A_1B_5C_1\),
  \(A_2B_1C_4\), \(A_2B_2C_1\), \(A_3B_1C_5\),
  \(A_3B_3C_3\), \(A_3B_4C_1\), \(A_4B_2C_5\),
  \(A_4B_4C_2\), \(A_5B_2C_2\), \(A_5B_5C_4\),
  \(A_6B_3C_4\), \(A_6B_5C_2\)\\
 & \(ABD\) &
  \(A_1B_2D_4\), \(A_1B_3D_5\), \(A_2B_3D_3\),
  \(A_2B_4D_2\), \(A_2B_5D_5\), \(A_3B_2D_3\),
  \(A_3B_5D_2\), \(A_4B_1D_1\), \(A_4B_5D_4\),
  \(A_5B_1D_2\), \(A_5B_4D_3\), \(A_6B_1D_5\),
  \(A_6B_2D_1\), \(A_6B_4D_4\)\\
 & \(ACD\) &
  \(A_1C_2D_2\), \(A_1C_4D_3\), \(A_2C_2D_4\),
  \(A_2C_5D_1\), \(A_3C_2D_5\), \(A_3C_4D_4\),
  \(A_4C_1D_5\), \(A_4C_3D_3\), \(A_4C_4D_2\),
  \(A_5C_1D_1\), \(A_5C_3D_4\), \(A_5C_5D_5\),
  \(A_6C_1D_3\), \(A_6C_5D_2\)\\
 & \(BCD\) &
  \(B_1C_1D_4\), \(B_1C_2D_3\), \(B_2C_3D_2\),
  \(B_2C_4D_5\)\\

\end{longtable}
}

\bigskip
\bigskip

{\bf Acknowledgements.} The first author was supported by the
National Natural Science Foundation of China (No. 12201472).

\section*{Declaration of Generative AI Use}
The authors used ChatGPT to assist with numerical verification and the selection of suitable parameter values in the proofs of Lemmas~\ref{lem4.4} and~\ref{lem4.5}, as well as with the construction of the explicit triangle packings presented in Table~\ref{tab5}. ChatGPT was also used to improve the language and readability of the manuscript. The authors take full responsibility for the accuracy and integrity of the work.


\begin{thebibliography}{99}

\bibitem{Bonamy2022}
M. Bonamy, Ł. Bożyk, A. Grzesik, M. Hatzel, T. Masařík, J. Novotná and K. Okrasa, Tuza’s conjecture for threshold graphs,
\emph{Discrete Math. Theor. Comput. Sci.} \textbf{24} (2022), $\#$24.

\bibitem{Botler2021}
F. Botler, C.G. Fernandes and J. Gutiérrez,
On Tuza’s conjecture for triangulations and graphs with small treewidth,
\emph{Discrete Math.} \textbf{344} (2021), 112281.

\bibitem{ChahuaGutierrez}
L. Chahua and J. Guti\'errez,
On Tuza's conjecture in dense graphs,
\emph{Discrete Appl. Math.} \textbf{377} (2025), 225–233.

\bibitem{Cui2009}
Q. Cui, P. Haxell and W. Ma,
Packing and covering triangles in planar graphs,
\emph{Graphs Combin.} \textbf{25} (2009), 817–824.

\bibitem{Diestel2010}
R. Diestel,
\emph{Graph Theory}. 4th ed., Grad. Texts in Math., vol.~173,
Springer, Heidelberg, 2010.

\bibitem{Haxell1999}
P.E. Haxell,
Packing and covering triangles in graphs,
\emph{Discrete Math.} \textbf{195} (1999), 251–254.

\bibitem{Haxell1998}
P.E. Haxell and Y. Kohayakawa,
Packing and covering triangles in tripartite graphs,
\emph{Graphs Combin.} \textbf{14} (1998), 1–10.

\bibitem{Haxell2012}
P. Haxell, A. Kostochka and S. Thomassé,
Packing and covering triangles in $K_4$-free planar graphs,
\emph{Graphs Combin.} \textbf{28} (2012), 653–662.

\bibitem{Lakeshmanan2012}
S. Aparna Lakshmanan, Cs. Bujtás and Zs. Tuza,
Small edge sets meeting all triangles of a graph,
\emph{Graphs  Combin.} \textbf{28} (2012), 381–392.

\bibitem{Munaro2018}
A. Munaro,
Triangle packings and transversals of some $K_4$-free graphs,
\emph{Graphs Combin.} \textbf{34} (2018), 647–668.

\bibitem{NingWangZeng}
B. Ning, X. Wang and J. Zeng,
Resolving two problems on Tuza's conjecture in dense graphs,
\emph{Discrete Appl. Math.} \textbf{400} (2027), 1–6.

\bibitem{Puleo2015}
G.J. Puleo,
Tuza’s conjecture for graphs with maximum average degree less than 7,
\emph{European J. Combin.} \textbf{49} (2015), 134–152.

\bibitem{Szestopalow2016}
M. Szestopalow,
Matchings and covers in hypergraphs,
Ph.D. thesis, University of Waterloo, Waterloo, 2016.

\bibitem{Tuza1984}
Zs. Tuza,
Conjecture, in \emph{Finite and Infinite Sets},
Proc. Sixth Hungarian Combinatorial Colloquium, Eger, Hungary, 1981, Colloq. Math. Soc.
J\'anos Bolyai 37, North-Holland, Amsterdam, 1984, p.~888.

\bibitem{Tuza1990}
Zs. Tuza,
A conjecture on triangles of graphs,
\emph{Graphs Combin.} \textbf{6} (1990), 373–380.

\bibitem{Vuong2026}
N.M. Vuong,
A third of the way from 3 to 2: An improved upper bound for Tuza's conjecture,
preprint, {\mbox{arXiv:2612.12882}} (2026).

\bibitem{Werra1971}
D. de Werra,
Equitable colorations of graphs,
\emph{Rev. Française Informat. Recherche Opérationnelle} \textbf{5} (1971), 3–8.

\end{thebibliography}
\end{document}